\documentclass[preprint,11pt,1p,nopreprintline]{elsarticle}

\usepackage{hyperref}
\usepackage{amsmath,amssymb,amsopn,amsfonts,mathrsfs,amsbsy,amscd}
\usepackage{longtable}
\usepackage{color}
\usepackage{graphicx}
\usepackage[all,cmtip]{xy}
\usepackage{amsthm}
\usepackage{mathtools}
\usepackage{extarrows}
\usepackage{stmaryrd}
\usepackage{relsize}
\usepackage{MnSymbol}
\theoremstyle{plain}
\newtheorem{theorem}{Theorem}[section]

\newtheorem{lemma}[theorem]{Lemma}
\newtheorem{corollary}[theorem]{Corollary}

\theoremstyle{definition}

\newcommand{\somk}{\displaystyle\sum_{k=1}^{\dim(\ai)}}
\newcommand{\ro}{\circ}
\newcommand{\somi}{\displaystyle\sum_{i=1}^{\dim(V)}}
\newcommand{\somj}{\displaystyle\sum_{j=1}^{\dim(V)}}
\newcommand{\somij}{\displaystyle\sum_{i,j=1}^{\dim(V)}}

\newcommand{\met}{\langle\cdot\,,\cdot\rangle}
\newcommand{\rel}{\mathbb{R}}
\newcommand{\nat}{\mathbb{N}}

\newcommand{\n}{\nabla}

\newcommand{\et}{\quad \textnormal{and}\quad}
\newcommand{\id}{\operatorname{Id}}
\newcommand{\pr}{\operatorname{pr}}

\newcommand{\tr}{\operatorname{tr}}
\newcommand{\A}{\operatorname{A}}

\newcommand{\g}{\mathfrak{g}}
\newcommand{\ai}{\mathfrak{a}}
\newcommand{\h}{\mathfrak{h}}
\newcommand{\m}{\mathfrak{m}}
\newcommand{\so}{\mathfrak{so}}
\newcommand{\Ad}{\operatorname{Ad}}
\newcommand{\ad}{\operatorname{ad}}

\newcommand{\GL}{\operatorname{GL}}

\newcommand{\LS}{\operatorname{L}}

\numberwithin{equation}{section}

\newcommand{\D}{\operatorname{D}}
\newcommand{\gl}{\mathfrak{gl}}
\newcommand{\cro}{[\,\cdot\,,\cdot\,]}

\newcommand{\F}{\operatorname{F}}

\newcommand{\metv}{\met_V}
\newcommand{\metg}{\met_{\g}}
\newcommand{\mete}{\met_{E}}
\newcommand{\crog}{\cro^{\g}}
\newcommand{\ric}{\mathbf{ric}}
\newcommand{\rico}{\mathbf{Ric}}
\newcommand{\Hom}{\operatorname{Hom}}
\newcommand{\pro}{\operatorname{pr}_1}

\newcommand{\adg}{\ad^\g}
\newcommand{\Au}{\A_{\widetilde{u}}}
\newcommand{\DT}{\operatorname{DT}}
\newcommand{\ev}{\mathfrak{e}(V)}
\newcommand{\uoi}{u^o_i}
\newcommand{\uoj}{u^o_j}
\newcommand{\vx}{\mathrm{v}_x}
\newcommand{\vy}{\mathrm{v}_y}
\newcommand{\va}{\mathrm{v}_a}
\newcommand{\ma}{\operatorname{M}}
\newcommand{\maa}{\operatorname{M}^\mathrm{a}}
\newcommand{\mas}{\operatorname{M}^\mathrm{s}}
\newcommand{\p}{\operatorname{P}}
\newcommand{\q}{\operatorname{Q}}
\newcommand{\Bi}{\operatorname{B}_i}
\newcommand{\co}{\operatorname{C}}
\newcommand{\syma}{\operatorname{Sym}(\ai,\met^\ai)}
\newcommand{\Ll}{\LS^\mathrm{g}}

\date{}
\begin{document}

\begin{frontmatter}

\title{\textbf{On Ricci-flat homogeneous Riemannian manifolds}}

\author[l1,l2]{Charif Bourzik}
\ead{bourzikcharif@gmail.com}
\author[l1]{Othmane Dani}
\ead{othmanedani@gmail.com}
\author[l1]{Mehdi Nabil}
\ead{mehdi1nabil@gmail.com}
\author[l1]{Abdelhak Abouqateb}
\ead{a.abouqateb@uca.ac.ma}
\address[l1]{MAIST Laboratory, Faculty of Sciences and Technologies, Cadi Ayyad University, B.P. 549 Gueliz, 40000 Marrakesh, Morocco.}
\address[l2]{Higher Institute of Nursing and Health Techniques, Marrakesh, Morocco.}

\begin{abstract}
In this paper we provide an algebraic proof of the classical result stating that every Ricci-flat homogeneous Riemannian manifold is flat.
\end{abstract}

\end{frontmatter}	
	
\section{Introduction} \label{Introduction}

Let $(V,\met_V)$ be a Euclidean space. An algebraic curvature tensor on $V$ is a skew-symmetric bilinear map $\mathcal{R}:V\times V\to\so(V,\metv)$ such that:
\begin{equation*}
\mathcal{R}(u,v)w+\mathcal{R}(w,u)v+\mathcal{R}(v,w)u=0,\qquad\forall\,u,v,w\in V.
\end{equation*}
The triple $(V,\metv,\mathcal{R})$ consisting of a Euclidean space $(V,\metv)$ endowed with an algebraic curvature tensor $\mathcal{R}$, is called a \textit{curved} Euclidean space. The algebraic Ricci curvature tensor of $(V,\metv,\mathcal{R})$ is defined as follows:
\begin{equation*}
\langle\rico(u),v\rangle_V\,=\,\ric(u,v)\,:=\,\tr\big(w\mapsto\mathcal{R}(w,u)v\big).
\end{equation*}
A curved Euclidean space $(V,\metv,\mathcal{R})$ is called \textit{flat} (resp. \textit{Ricci-flat}) if $\mathcal{R}=0$ (resp. $\rico=0$). Clearly that any flat curved Euclidean space is Ricci-flat. The aim of the present paper is to prove the following result:
\begin{theorem}\label{mainresult}
Let $(V,\metv,\mathcal{R})$ be a Ricci-flat curved Euclidean space. Assume that there exists a vector subspace $\g$ of $V\times\so(V,\metv)$ which projects onto $V$ and is a Lie algebra under the operation
\begin{equation}\label{Liebrack}
\big[(u,X),(v,Y)\big]^\g:=\big(X(v)-Y(u),[X,Y]-\mathcal{R}(u,v)\big),
\end{equation}
for $(u,X),\,(v,Y)\in V\times\so(V,\metv)$. Then, $(V,\metv,\mathcal{R})$ is flat.
\end{theorem}

The notion of a curved Euclidean space is motivated by the local geometry of Riemannian manifolds. Indeed, given a Riemannian manifold $(M,\mathrm{g})$ and a point $p\in M$, the tangent space $T_pM$ endowed with the inner product $\mathrm{g}_p$ and the Riemann curvature tensor $\mathcal{R}^\mathrm{g}_p$ provides a natural example of a curved Euclidean space (e.g. \cite[Chapter 7]{Lee}). Thus, a curved Euclidean space provides an algebraic model of the pointwise Riemannian geometry of a manifold. This viewpoint is particularly relevant in the setting of homogeneous Riemannian manifolds, which are Riemannian manifolds admitting a Lie group acting smoothly, transitively, and by isometries on them. More precisely, fixing a reductive decomposition of the Lie algebra of the transitive Lie group (see \cite[p. 210]{KowSz}), the invariant Riemannian metric and the Riemannian curvature tensor at the origin determine a curved Euclidean space that encodes the local Riemannian geometry of the entire manifold. Hence, as a direct consequence of Theorem \ref{mainresult}, we obtain (cf. \cite{AK}):

\begin{corollary}[Alekseevskii-Kimel’fel’d]\label{Alkseee}
A homogeneous Riemannian manifold $(M,\mathrm{g})$ is Ricci-flat if and only if it is flat.
\end{corollary}

The above corollary was also established in \cite[p. 553]{Ber}, where the proof relies on the Cheeger-Gromoll Splitting Theorem (see \cite{CG}). It can also be derived from the so-called Gap Theorem (cf. \cite[p. 4435]{Boh}). However, the proofs available in the literature are based on essentially analytic arguments. In this regard, the authors of \cite{Boh} explicitly raised the question of whether an algebraic proof of this corollary could be obtained (see \cite[p. 4436]{Boh}). To the best of our knowledge, no such proof has appeared in the literature. The purpose of the present work is to fill this gap by providing a purely algebraic proof.\\

The paper is organized as follows. In Section \ref{S2} we introduce our notations and establish our key result, namely Theorem \ref{theoS2}. Section \ref{S4} is then dedicated to the proof of the main theorem (Theorem \ref{mainresult}) as well as Corollary \ref{Alkseee}.

\section{Preliminaries}\label{S2}

Before turning to the main result of this section, which is Theorem \ref{theoS2}, we introduce some general notation and conventions. Let $(V,\metv)$ be a Euclidean space, and let $\so(V,\metv)$ denotes the Lie algebra consisting of $\metv$-skew-adjoint linear endomorphisms of $V$. The vector space $\ev:=V\times\so(V,\metv)$ will be endowed with the inner product:
\begin{equation}\label{innerprodg}
\langle(u,X),(v,Y)\rangle_{\ev}:=\langle u,v\rangle_V-\tr(X\ro Y).
\end{equation}
We denote by $\operatorname{pr}_1:\ev\to V,\,x\mapsto \vx$ the projection onto the first component, and by $\operatorname{pr}_2:\ev\to \so(V,\metv),\, x\mapsto \A_x$ the projection onto the second component. For $(E,\mete)$ another Euclidean space, we denote by $\Hom(V,E)$ the set of linear maps $T:V\to E$ which we equip with the following inner product:
\begin{equation}\label{innerHom}
\llangle T_1,T_2\rrangle_{\Hom(V,E)}:=\tr(T_1^*\ro T_2),
\end{equation}
where $T^*:E\to V$ is the linear map given by:
\begin{equation*}
\langle T^*(w),u\rangle_V=\langle T(u),w\rangle_E,
\end{equation*}
for any $u\in V$ and $w\in E$. In the case where $(E,\mete)$ is just $(V,\metv)$, $\Hom(V,E)$ will be denoted $\gl(V)$. For a direct sum decomposition of a vector space $V=U\oplus W$, we represent the linear projection of an element $v\in V$
onto the vector subspace $U$ (resp. $W$) as $v_U$ (resp. $v_W$).\vspace{2mm}

The purpose of this section is to establish the following theorem, which plays a central role in the proof of Theorem \ref{mainresult}.

\begin{theorem}\label{theoS2}
Let $(V,\metv,\mathcal{R})$ be a Ricci-flat curved Euclidean space, and let $\g$ be a vector subspace of $\ev$ satisfying the hypotheses of Theorem \textnormal{\ref{mainresult}}. Then, any nonzero minimal ideal $\ai$ of $(\g,\crog)$ admits an inner product $\met^\ai$ for which $\adg_{x|\ai}:\ai\to\ai$ is skew-adjoint, i.e., $\adg_{x|\ai}\in\so(\ai,\met^\ai)$, for any $x\in\g$.
\end{theorem}

In what follows, $(V,\metv,\mathcal{R})$ will be a curved Euclidean space, and $\g\subset\ev$ a vector subspace satisfying the conditions of Theorem \ref{mainresult}, meaning that:
\begin{enumerate}
\item[$\bullet$] The restriction of $\operatorname{pr}_1:\ev\to V$ to $\g$ is surjective, i.e., $\pro(\g)=V$;
\item[$\bullet$] \(\mathfrak g\) is stable under the skew-symmetric bilinear map $\cro^\g$ defined in \eqref{Liebrack}, and the restriction of this map to \(\mathfrak g\) endows \(\mathfrak g\) with a Lie algebra structure.
\end{enumerate}
Denote by $\metg$ the restriction of \eqref{innerprodg} to $\g$, and put:
\begin{equation*}
\h:=\ker\big(\operatorname{pr}_{1|\g}\big)=\Big\{(0,Z)\in\g\,\big|\,\,Z\in\so(V,\metv)\Big\},\quad\et\quad \m:=\h^{\perp_{\metg}}.
\end{equation*}
Clearly that $\g=\h\oplus\m$, $\h$ is a Lie subalgebra of $(\g,\crog)$, $\adg_z\in\so(\g,\metg)$ for any $z\in\h$, and $[\h,\m]^\g\subseteq\m$. In particular, the restriction of $\operatorname{pr}_1$ to $\m$ gives rise to the following linear isomorphisms:
\begin{equation*}\label{iso}
\operatorname{pr}_{1|\m}:\,\m\xlongrightarrow{\cong} V,\,\, x=(\vx,\A_x)\longmapsto \vx,\et \left(\operatorname{pr}_{1|\m}\right)^{-1}:\, V \xlongrightarrow{\cong}\m,\, u\longmapsto \widetilde{u}=(u,\Au).
\end{equation*}
Consequently, $\big[z,\widetilde{u}\big]^\g=\widetilde{\A_z(u)}$ for any $z=(0,\A_z)\in\h$ and $u\in V$. Define:
\begin{equation*}
\LS:V\times V\longrightarrow V,\quad (u,v)\longmapsto \LS_u(v):=\Au(v).
\end{equation*}
Moreover, consider the skew-symmetric bilinear map given by:
\begin{equation*}
\phi:V\times V\longrightarrow V,\quad (u,v)\longmapsto \pro\Big(\big[\widetilde{u},\widetilde{v}\big]^\g_\m\Big),
\end{equation*}
and the following skew-symmetric bilinear map:
\begin{equation*}
	\psi:V\times V\longrightarrow \h,\quad (u,v)\longmapsto \big[\widetilde{u},\widetilde{v}\big]^\g_\h.
\end{equation*}
For any $u,v\in V$, we compute:
\begin{eqnarray*}
\big(0,\A_{\psi(u,v)}\big)&=&\psi(u,v)\\
&=&\big[\widetilde{u},\widetilde{v}\big]^\g-\big[\widetilde{u},\widetilde{v}\big]^\g_\m\\
&\overset{\eqref{Liebrack}}{=}&\Big(\LS_u(v)-\LS_v(u),\big[\LS_u,\LS_v\big]-\mathcal{R}(u,v)\Big)-\Big(\phi(u,v),\A_{\widetilde{\phi(u,v)}}\Big)\\
&=&\Big(\LS_u(v)-\LS_v(u)-\phi(u,v),\big[\LS_u,\LS_v\big]-\mathcal{R}(u,v)-\LS_{\phi(u,v)}\Big).
\end{eqnarray*}
Thus,
\begin{equation}\label{Torsifree}
\phi(u,v)=\LS_u(v)-\LS_v(u),\,\,\et\,\,\mathcal{R}(u,v)=\big[\LS_u,\LS_v\big]-\LS_{\phi(u,v)}-\A_{\psi(u,v)}.
\end{equation}
In addition, using $\LS_u\in\so(V,\metv)$ for any $u\in V$, one can deduce that:
\begin{equation}\label{Kozul}
2\langle \LS_u(v),w\rangle_V=\langle\phi(u,v),w\rangle_V+\langle\phi(w,u),v\rangle_V+\langle\phi(w,v),u\rangle_V.
\end{equation}

To prove Theorem \ref{theoS2}, we first establish two auxiliary lemmas. Let us start with the following one:

\begin{lemma}\label{L2}
Let $(E,\mete)$ be a Euclidean space, $\Gamma:\g\to\so(E,\mete)$ a linear map, and $T_0\in\Hom(V,E)$. Define:
\begin{equation*}
\D^\Gamma:\g\longrightarrow\gl\big(\Hom(V,E)\big),\quad x\longmapsto\D^\Gamma_x,
\end{equation*}
with $\D^\Gamma_x:\Hom(V,E)\to \Hom(V,E),\,\,T\mapsto\Gamma_x\ro T-T\ro\A_x$, and 
\begin{equation*}
\DT_0^\Gamma:V\times V\longrightarrow E,\quad (u,v)\longmapsto \left(D_{\widetilde{u}}^\Gamma T_0\right)(v). 
\end{equation*}
Let $(u^o_1,\ldots,u^o_{\dim(V)})$ be an orthonormal basis of $(V,\metv)$. The following assertions hold:
\begin{enumerate}
\item[$1.$] For any $x\in\g$, we have $\D^\Gamma_x\in\so\Big(\Hom(V,E),\llangle\cdot\,,\cdot\rrangle_{\Hom(V,E)}\Big)$;
\item[$2.$] Assume that $\D_z^\Gamma T_0=0$ for any $z\in\h$, and $\DT^\Gamma_0:V\times V\to E$ is skew-symmetric, i.e., $\DT^\Gamma_0(u,v)=-\DT^\Gamma_0(v,u)$. Then,
\begin{equation}\label{epsi-1}
\sum_{i,j=1}^{\dim(V)}\Big|\Big|\DT^\Gamma_0(u^o_i,u^o_j) \Big|\Big|_E^2=\sum_{i=1}^{\dim(V)}\big\langle T_0\big(\rico(u_i^o)\big),T_0(u^o_i)\big\rangle_E+\sum_{i,j=1}^{\dim(V)}\big\langle \rho^\Gamma(\uoi,\uoj)T_0(\uoi),T_0(\uoj)\big\rangle_E;
\end{equation}
\item[$3.$] Assume that $\D_z^\Gamma T_0=0$ for any $z\in\h$, $\DT^\Gamma_0:V\times V\to E$ is symmetric, i.e., $\DT^\Gamma_0(u,v)=\DT^\Gamma_0(v,u)$, and $\sum_{i=1}^{\dim(V)}\DT^\Gamma_0(u^o_i,u^o_i)=0$. Then,
\begin{equation}\label{epsi1}
-\sum_{i,j=1}^{\dim(V)}\Big|\Big|\DT^\Gamma_0(u^o_i,u^o_j) \Big|\Big|_E^2=\sum_{i=1}^{\dim(V)}\big\langle T_0\big(\rico(u_i^o)\big),T_0(u^o_i)\big\rangle_E+\sum_{i,j=1}^{\dim(V)}\big\langle \rho^\Gamma(\uoi,\uoj)T_0(\uoi),T_0(\uoj)\big\rangle_E,
\end{equation}
\end{enumerate}
where $\rho^\Gamma:V\times V\to\so(E,\mete),\,\, (u,v)\mapsto\big[\Gamma_{\widetilde{u}},\Gamma_{\widetilde{v}}\big]-\Gamma_{[\widetilde{u},\widetilde{v}]^\g}$.
\end{lemma}

\begin{proof}
For the first assertion, we have:
\begin{eqnarray*}
\llangle\D^\Gamma_xT_1,T_2\rrangle_{\Hom(V,E)}+\llangle T_1,\D^\Gamma_xT_2\rrangle_{\Hom(V,E)}&\overset{\eqref{innerHom}}{=}&\tr\big((\D^\Gamma_xT_1)^*\ro T_2\big)+\tr\big((T_1^*\ro(\D^\Gamma_xT_2)\big)\\
&=&\tr\big(T_1^*\ro\Gamma_x^*\ro T_2\big)-\tr\big(\A_x^*\ro T_1^*\ro T_2\big)\\
&&+\tr\big(T_1^*\ro\Gamma_x\ro T_2\big)-\tr\big(T_1^*\ro T_2\ro\A_x\big)\\
&=&\tr\big(T_1^*\ro\Gamma_x^*\ro T_2\big)-\tr\big(T_1^*\ro T_2\ro\A_x^*\big)\\
&&+\tr\big(T_1^*\ro\Gamma_x\ro T_2\big)-\tr\big(T_1^*\ro T_2\ro\A_x\big)\\
&=&0,
\end{eqnarray*}
where the last equality follows from $\A_x\in\so(V,\metv)$ and $\Gamma_x\in\so(E,\mete)$. For the second and third assertions, assume that \(\D^\Gamma_zT_0=0\) for all \(z\in\h\), and that \(\DT_0^\Gamma\) is either skew-symmetric or symmetric, meaning $\DT_0^\Gamma(u,v)=\varepsilon\DT_0^\Gamma(v,u)$ with $\varepsilon\in\{-1,1\}$. Next, for any $u,v\in V$, put:
\begin{eqnarray*}
\D^{\Gamma,2}_{u,v}T_0&:=&\D^\Gamma_{\widetilde{u}}\left(\D^\Gamma_{\widetilde{v}}T_0\right)-\D^\Gamma_{\widetilde{\LS_u(v)}}T_0\\
&=&\Gamma_{\widetilde{u}}\ro\Gamma_{\widetilde{v}}\ro T_0-\Gamma_{\widetilde{u}}\ro T_0\ro \LS_v-\Gamma_{\widetilde{v}}\ro T_0\ro\LS_u+T_0\ro\LS_v\ro\LS_u-\Gamma_{\widetilde{\LS_u(v)}}\ro T_0+T_0\ro\A_{\widetilde{\LS_u(v)}}.
\end{eqnarray*}
A straightforward computation yields that:
\begin{equation*}
\left(\D^{\Gamma,2}_{u,v}T_0\right)(w)\,=\,\Gamma_{\widetilde{u}}\left(\DT_0^\Gamma(v,w)\right)-\DT^\Gamma_0\big(\LS_u(v),w\big)-\DT^\Gamma_0\big(v,\LS_u(w)\big)\,=\,\varepsilon\left(\D^{\Gamma,2}_{u,w}T_0\right)(v).
\end{equation*}
Moreover, using \eqref{Torsifree}, one can deduce that:
\begin{eqnarray*}
\left(\D^{\Gamma,2}_{u,v}-\D^{\Gamma,2}_{v,u}\right)T_0&=&\big[\Gamma_{\widetilde{u}},\Gamma_{\widetilde{v}}\big]\ro T_0-\Gamma_{\widetilde{\phi(u,v)}}\ro T_0-T_0\ro\big[\LS_u,\LS_v\big]+T_0\ro\LS_{\phi(u,v)}\\
&=&\rho^\Gamma(u,v)\ro T_0-T_0\ro\mathcal{R}(u,v)+\D^\Gamma_{\psi(u,v)}T_0\\
&=&\rho^\Gamma(u,v)\ro T_0-T_0\ro\mathcal{R}(u,v),
\end{eqnarray*}
where the last equality follows from the fact that $\psi(u,v)\in\h$. Therefore,
\begin{eqnarray*}
\somi \left(\D^{\Gamma,2}_{\uoi,\uoi}T_0\right)(v)&=&\varepsilon\somi\left(\D^{\Gamma,2}_{\uoi,v}T_0\right)(\uoi)\\
&=&\varepsilon\somi\rho^\Gamma(\uoi,v)T_0(\uoi)-\varepsilon\somi T_0\big(\mathcal{R}(\uoi,v)\uoi\big)+\varepsilon\somi\left(\D^{\Gamma,2}_{v,\uoi}T_0\right)(\uoi)\\
&=&\varepsilon\somi\rho^\Gamma(\uoi,v)T_0(\uoi)+\varepsilon\,T_0\big(\rico(v)\big)+\varepsilon\somi\left(\D^{\Gamma,2}_{v,\uoi}T_0\right)(\uoi).
\end{eqnarray*}
If $\varepsilon=-1$, then clearly $\big(\D^{\Gamma,2}_{v,\uoi}T_0\big)(\uoi)=0$. When $\varepsilon=1$, the assumption $\sum_{i=1}^{\dim(V)}\DT^\Gamma_0(u^o_i,u^o_i)=0$ is required to show that the third term in the last equality above vanishes. More precisely, we have:
\begin{eqnarray*}
\somi\left(\D^{\Gamma,2}_{v,\uoi}T_0\right)(\uoi)&=&\somi\Gamma_{\widetilde{v}}\left(\DT_0^\Gamma(\uoi,\uoi)\right)-\DT^\Gamma_0\big(\LS_v(\uoi),\uoi\big)-\DT^\Gamma_0\big(\uoi,\LS_v(\uoi)\big)\\
&=&-2\somi\DT^\Gamma_0\big(\LS_v(\uoi),\uoi\big).
\end{eqnarray*}
However, since $\LS_v\in\so(V,\metv)$, write $\LS_v(\uoi)=\sum_{i=1}^{\dim(V)}\ell_{ji}(v)\uoj$ with $\ell_{ji}(v)=-\ell_{ij}(v)$, we obtain that:
\begin{eqnarray*}
\somi\DT^\Gamma_0\big(\LS_v(\uoi),\uoi\big)&=&\somij\ell_{ji}(v)\DT^\Gamma_0(\uoj,\uoi)\\
&=&-\somij\ell_{ij}(v)\DT^\Gamma_0(\uoi,\uoj)\\
&=&-\somj\DT^\Gamma_0\big(\LS_v(\uoj),\uoj\big).
\end{eqnarray*}
In summary, we have proved the following:
\begin{equation*}
\somi\left(\D^{\Gamma,2}_{\uoi,\uoi}T_0\right)(v)\,\,=\,\varepsilon\,T_0\big(\rico(v)\big)+\varepsilon\somi\rho^\Gamma(\uoi,v)T_0(\uoi).
\end{equation*}
Substitute $v=\uoj$, take the inner product with $T_0(\uoj)$, and sum over $j$, The left-hand side of the above equality becomes:
\begin{eqnarray*}
\somij\big\langle\left(\D^{\Gamma,2}_{\uoi,\uoi}T_0\right)(u_j),T_0(u_j)\big\rangle_E&=&\somi\big\llangle\D^{\Gamma,2}_{\uoi,\uoi}T_0,T_0\big\rrangle_{\Hom(V,E)}\\
&=&-\somi\big\llangle\D^{\Gamma}_{\widetilde{\uoi}}T_0,\D^{\Gamma}_{\widetilde{\uoi}}T_0\big\rrangle_{\Hom(V,E)}\\
&=&-\somij\big\langle\big(D_{\widetilde{\uoi}}^\Gamma T_0\big)(\uoj),\big(D_{\widetilde{\uoi}}^\Gamma T_0\big)(\uoj)\big\rangle_E\\
&=&-\sum_{i,j=1}^{\dim(V)}\Big|\Big|\DT^\Gamma_0(u^o_i,u^o_j) \Big|\Big|_E^2.
\end{eqnarray*}
Since the right-hand side follows immediately without further computation, this completes the proof of the identities \eqref{epsi-1} and \eqref{epsi1}.
\end{proof}

The next lemma will also be needed to prove Theorem \ref{theoS2}.

\begin{lemma}
	Assume that $(V,\metv,\mathcal{R})$ is Ricci-flat. Then, for any ideal $\ai$ of $(\g,\crog)$, we have:
	\begin{equation}\label{trac=0}
		\tr\big(\adg_{x|\ai}\big)=0,\qquad\forall\,x\in\g.
	\end{equation}
	In particular, $(\g,\crog)$ is unimodular, and for any orthonormal basis $(u^o_1,\ldots,u^o_{\dim(V)})$ of $(V,\metv)$, the following equality holds:
	\begin{equation}\label{zerosum}
		\somi\LS_{\uoi}(\uoi)=0.
	\end{equation}
\end{lemma}

\begin{proof}
	First, since $\g=\h\oplus\m$, and $\adg_z\in\so(\g,\metg)$ for any $z\in\h$, it suffices to prove that $\chi=0$, where
	\begin{equation*}
		\chi:\m\longrightarrow\rel,\quad x\longmapsto \tr\big(\adg_{x|\ai}\big).
	\end{equation*}
	Let $u_0\in V$ be the unique element satisfying $\langle u_0,u\rangle_V=\chi(\widetilde{u})$ for all $u\in V$. For any $z=(0,\A_z)\in\h$ and $u\in V$, we have:
	\begin{equation*}
		\langle \A_z(u_0),u\rangle_V=-\langle u_0,\A_z(u)\rangle_V=-\chi([z,\widetilde{u}]^\g)=0.
	\end{equation*}
	Thus, $\A_z(u_0)=0$ for any $z\in\h$, or equivalently, $\big[\h,\widetilde{u}_0\big]^\g=\{0\}$. Further, for $u,v\in V$, we have:
	\begin{equation}\label{l1p}
		\langle\phi(u,v),u_0\rangle_V=\chi\left(\big[\widetilde{u},\widetilde{v}\big]^\g_\m\right)=\tr\Big(\adg_{[\widetilde{u},\widetilde{v}]^\g\big|\ai}\Big)-\tr\Big(\adg_{[\widetilde{u},\widetilde{v}]^\g_\h\big|\ai}\Big)=0.
	\end{equation}
	Define $\Phi_0:V\to V,\,\, u\mapsto\phi(u_0,u)$, $\Phi_0^\mathrm{a}:=\tfrac{1}{2}\left(\Phi_0-\Phi_0^*\right)$, and $\Phi_0^\mathrm{s}:=\tfrac{1}{2}\left(\Phi_0+\Phi_0^*\right)$. Combining \eqref{l1p} with \eqref{Kozul}, one can easily conclude that:
	\begin{equation*}
		\LS_u(u_0)=-\Phi_0^\mathrm{s}(u),\quad\et\quad\LS_{u_0}(u)=\Phi_0^\mathrm{a}(u),
	\end{equation*}
	for any $u\in V$. Further, using $\Phi_0(u_0)=\A_z(u_0)=0$ for $z\in\h$, the equalities above, and \eqref{Torsifree}, we compute:
	\begin{eqnarray*}
		\mathcal{R}(u,u_0)u_0&=&\LS_{u}\ro\LS_{u_0}(u_0)-\LS_{u_0}\ro\LS_{u}(u_0)-\LS_{\phi(u,u_0)}(u_0)\,-\A_{\psi(u,u_0)}(u_0)\\
		&=&\Phi_0^\mathrm{a}\ro\Phi_0^\mathrm{s}(u)-\Phi_0^\mathrm{s}\ro\Phi_0(u)\\
		&=&\Big[\Phi_0^\mathrm{a},\Phi_0^\mathrm{s}\Big](u)-\Phi_0^\mathrm{s}\ro\Phi_0^\mathrm{s}(u).
	\end{eqnarray*}
	It follows that $\tr\big(\Phi_0^\mathrm{s}\ro\Phi_0^\mathrm{s}\big)=-\,\ric(u_0,u_0)=0$. Hence, $\Phi_0^\mathrm{s}=0$, and therefore $\Phi_0=\Phi_0^\mathrm{a}=\LS_{u_0}$. Now, since $\ai\cap\h\subset\ker\left(\adg_{\widetilde{u}_0|\ai}\right)$, $\adg_{\widetilde{u}_0|\ai}:\ai\to\ai$ gives rise to a linear endomorphism $\overline{\adg}_{\widetilde{u}_0|\ai}:\ai\big/\ai\cap\h\longrightarrow\ai\big/\ai\cap\h$ with $\tr\left(\adg_{\widetilde{u}_0|\ai}\right)=\tr\left(\overline{\adg}_{\widetilde{u}_0|\ai}\right)$. The linear map $\operatorname{pr}_{1|\ai}:\ai\to V$ has kernel $\ai\cap\h$, and therefore induces a linear isomorphism $\overline{\operatorname{pr}}_{1|\ai}:\ai\big/\ai\cap\h\xrightarrow{\cong}\operatorname{pr}_{1|\ai}(\ai)$. In addition, the following diagram
	\begin{equation*}
		\xymatrix{
			\ai\big/\ai\cap\h\ar[d]^\cong_{\overline{\operatorname{pr}}_{1|\ai}}\ar[rr]^{\overline{\adg}_{\widetilde{u}_0|\ai}} && \ai\big/\ai\cap\h\ar[d]_\cong^{\overline{\operatorname{pr}}_{1|\ai}}\\
			\operatorname{pr}_{1|\ai}(\ai)\ar[rr]^{\LS_{u_0}}&& \operatorname{pr}_{1|\ai}(\ai).	}
	\end{equation*}
	is commutatif. Indeed, for $a=(\va,\A_a)\in\ai$, using $[\widetilde{u}_0,\h]^\g=\{0\}$, we compute:
	\begin{eqnarray*}
		\operatorname{pr}_{1|\ai}\ro\adg_{\widetilde{u}_0|\ai}(a)&=&\operatorname{pr}_{1|\ai}\left(\big[\widetilde{u}_0,a_\m\big]^\g\right)\\
		&=&\operatorname{pr}_{1|\ai}\left(\Big[(u_0,\LS_{u_0}),(\va,\LS_{\va})\Big]^\g\right)\\
		&\overset{\eqref{Liebrack}}{=}&\LS_{u_0}(\va)-\underbrace{\LS_{\va}(u_0)}_{=0}\\
		&=&\LS_{u_0}\ro\operatorname{pr}_{1|\ai}(a).
	\end{eqnarray*}
	As a result, 
	\begin{equation*}
		\langle u_0,u_0\rangle_V=\chi(\widetilde{u})=\tr\left(\overline{\adg}_{\widetilde{u}_0|\ai}\right)=\tr\left(\LS_{u_0}\right)=0,
	\end{equation*}
	where the last equality follows from $\LS_{u_0}\in\so(V,\metv)$. This gives $u_0=0$, and hence establishes \eqref{trac=0}. For the last assertion, it follows from \eqref{Kozul} that:
	\begin{equation*}
		\somi\langle\LS_{\uoi}(\uoi),u\rangle_V\,=\somi\langle\phi(u,\uoi),\uoi\rangle_V=\tr(\adg_{\widetilde{u}}),
	\end{equation*}
	for any $u\in V$, where the last equality follows from $\widetilde{\phi(u,\uoi)}=\big[\widetilde{u},\widetilde{\uoi}\big]^\g_\m$ and $[\h,\m]^\g\subseteq\m$. So, take $\ai=\g$ in \eqref{trac=0} to conclude.
\end{proof}

We are now equipped with all the necessary ingredients to establish the main result of this section.

\begin{proof}[Proof of Theorem \textnormal{\ref{theoS2}}]
For any $x\in\g$, we denote by $\ma_x$ the linear endomorphism $\adg_{x|\ai}:\ai\to\ai$. At the first step, equip $\ai$ with the inner product $\met_\ai:=\met_{\g|\ai\times\ai}$, so all $\ma_z$ with $z\in\h$ are skew-adjoint, i.e., $\ma_z\in\so(\ai,\met_\ai)$. Take an orthonormal basis $(u^o_1,\ldots,u^o_{\dim(V)})$ of $(V,\metv)$ and write $\ma_i:=\ma_{\widetilde{\uoi}}$. Consider the subgroup $\mathcal{C}_\ai:=\big\{\q\in\GL(\ai)\,\big|\,\,\q\ro\ma_z=\ma_z\ro\q,\,\,\forall\,z\in\h\big\}$ of $\GL(\ai)$ and define: 
\begin{equation*}
\F:\mathcal{C}_\ai\longrightarrow \rel,\quad \q\longmapsto\somi\big\llangle\q\ro\ma_i\ro\q^{-1},\q\ro\ma_i\ro\q^{-1}\big\rrangle_{\gl(\ai)}.
\end{equation*}
Denote $\alpha:=\displaystyle\inf_{\q\in\mathcal{C}_\ai}\F(\q)$, and let $(\q_k)_{k\in\nat}$ be a minimizing sequence, meaning $\q_k\in\mathcal{C}_\ai$ for any $k\in\nat$ with $\displaystyle\lim_{k\to\infty}\F(\q_k)=\alpha$. Since $\lambda\q_k\in\mathcal{C}_\ai$ for every $k\in\nat$ and every positive real number $\lambda$, while $\F(\lambda\q_k)=\F(\q_k)$, we may assume without loss of generality that:
\begin{equation*}
\big|\big|\q_k\big|\big|_\infty:=\sup_{||a||_\ai=1}\big|\big|\q_k(a)\big|\big|_\ai\,=\,1,\qquad\forall\,k\in\nat.
\end{equation*}
In particular $(\q_k)_{k\in\nat}$ is bounded. Moreover, combining the inequality
\begin{equation*}
\llangle\q_k\ro\ma_i\ro\q_k^{-1},\q_k\ro\ma_i\ro\q_k^{-1}\big\rrangle_{\gl(\ai)}\leqslant\F(\q_k),\quad\forall\,k\in\nat,\,\,\forall\,i\in\{1,\ldots,\dim(V)\}
\end{equation*}
with the fact that $\big(\F(\q_k)\big)_{k\in\nat}$ is bounded, each sequence $\big(\q_k\ro\ma_i\ro\q_k^{-1}\big)_{k\in\nat}$ is bounded. Thus, by finite dimensionality, Bolzano-Weierstrass Theorem assure the existence of a common subsequence $(\p_k)_{k\in\nat}$ such that:
\begin{equation*}
\p_k\underset{k\to\infty}{\longrightarrow}\p,\quad\et\quad \p_k\ro\ma_i\ro\p_k^{-1}\underset{k\to\infty}{\longrightarrow}\Bi,
\end{equation*}
for any $i\in\{1,\ldots,\dim(V)\}$. Consequently, $\p\ro\ma_i=\Bi\ro\p$ and $\big|\big|\p\big|\big|_\infty=1$. So, $\p\neq 0$ and $\ma_i\big(\ker(\p)\big)\subseteq\ker(\p)$. Similarly, $\p\ro\ma_z=\ma_z\ro\p$ for all $z\in\h$, and in particular, $\ma_z\big(\ker(\p)\big)\subseteq\ker(\p)$. Using the the facts that $\widetilde{\uoi}$'s span $\m$ and $\g=\h\oplus\m$, we obtain that $\ker(\p)$ is an ideal of $(\g,\crog)$ which is strictly contained in $\ai$. By minimality of $\ai$, we deduce that $\ker(\p)=\{0\}$, and hence $\p\in\mathcal{C}_\ai$, which gives $\F(\p)=\alpha$. Define:
\begin{equation*}
\met^\ai:\ai\times\ai\longrightarrow\rel,\qquad (a,b)\longmapsto \langle a,b\rangle^\ai:=\langle \p(a),\p(b)\rangle_\ai.
\end{equation*}
Clearly that $\met^\ai$ is an inner product on $\ai$, and $\p:(\ai,\met^\ai)\to(\ai,\met_\ai)$ is an isometry. In what follows, $\ai$ will be endowed with $\met^\ai$, and all adjoints on \(\ai\) are understood to be taken with respect to $\met^\ai$. Since $\p\in\mathcal{C}_\ai$, we still have $\ma_z\in\so(\ai,\met^\ai)$ for any $z\in\h$. We claim that $\co:=\sum_{i=1}^{\dim(V)}\big[\ma_i,\ma^*_i\big]=0$. Indeed, let us first show that $\co$ commutes with $\ma_z$ for every $z\in\h$. Since $\big[\ma_i,\ma_i^*\big]^*=\big[\ma_i,\ma_i^*\big]$, the linear endomorphism $\co$ is self-adjoint, meaning that $\co^*=\co$. For $z\in\h$, write $\A_z(\uoi)=\sum_{j=1}^{\dim(V)}a_{ji}\uoj$. The skew-adjointness of $\A_z$, i.e., $\A_z\in\so(V,\met_V)$, gives $a_{ij}=-a_{ji}$. A direct computation, using the fact that $\g\to\gl(\ai),\,\,x\mapsto \ma_x$ is a linear representation, yields:
\begin{equation*}
	\left\{
	\begin{array}{r c l}\vspace{1mm}
\big[\ma_z,\ma_i\big]&=&\ma_{[z,\widetilde{\uoi}]^\g}\quad=\quad\ma_{\widetilde{\A_z(\uoi)}}\quad=\,\somj a_{ji}\ma_j;\\\vspace{1mm}
\big[\ma_z,\ma_i^*\big]&=&\big[\ma_z,\ma_i\big]^*\quad=\,\somj a_{ji}\ma_j^*.
	\end{array}
	\right.
\end{equation*}
As a consequence,
\begin{eqnarray*}
\big[\ma_z,\co\big]&=&\somi\Big[\big[\ma_z,\ma_i\big],\ma_i^*\Big]+\Big[\ma_i,\big[\ma_z,\ma_i^*\big]\Big]\\
&=&\somij a_{ji}\big[\ma_j,\ma_i^*\big]+a_{ji}\big[\ma_i,\ma_j^*\big]\\
&=&\somij (a_{ij}+a_{ji})\big[\ma_i,\ma_j^*\big]\\
&=&0.
\end{eqnarray*}
Combining this with the continuity of the function $t\mapsto\det(\id_\ai-t\co)$ at $0$, one can find a positive real number $\delta$ such that $\co_t:=\id_\ai+t\co\in\mathcal{C}_\ai$ for all $t\in(-\delta,\delta)$. Consider the following smooth function:
\begin{equation*}
f:(-\delta,\delta)\longrightarrow \rel,\quad t\longmapsto\somi\big\llangle\co_t\ro\ma_i\ro\co_t^{-1},\co_t\ro\ma_i\ro\co_t^{-1}\big\rrangle_{\gl(\ai),\met^\ai}=\F(\p\ro\co_t).
\end{equation*}
Since $f(0)=\F(\p)=\alpha$, $f$ has a local minimum at $t=0$. Using the fact that $\co^*=\co$, we compute:
\begin{eqnarray*}
0&=&\frac{1}{2}\frac{\mathrm{d}}{\mathrm{dt}}_{\big|_{t=0}} f(t)\\
&=&\somi\big\llangle\big[\co,\ma_i\big],\ma_i\big\rrangle_{\gl(\ai),\met^\ai}\\
&\overset{\eqref{innerHom}}{=}&\somi\tr\Big(\big[\co,\ma_i\big]^*\ro\ma_i\Big)\\
&=&\somi\tr\Big(\big[\ma_i^*,\co\big]\ro\ma_i\Big)\\
&=&\somi\tr\Big(\co\ro\big[\ma_i,\ma_i^*\big]\Big)\\
&=&\tr\big(\co\ro\co\big).
\end{eqnarray*}
As a result, $\co=\sum_{i=1}^{\dim(V)}\big[\ma_i,\ma^*_i\big]=0$. Next, for each $x\in\g$, write $\ma_x=\maa_x+\mas_x$ with $\maa_x:=\tfrac{1}{2}\left(\ma_x-\ma_x^*\right)$ and $\mas_x:=\tfrac{1}{2}\left(\ma_x+\ma_x^*\right)$. Clearly that $\ma_z=\maa_z$, or equivalently, $\mas_z=0$ for any $z\in\h$. Further, the representation property gives:
\begin{equation}\label{repre}
	\left\{
	\begin{array}{r c l}\vspace{1mm}
		\maa_{[x,y]^\g}&=&\big[\maa_x,\maa_y\big]+\big[\mas_x,\mas_y\big];\\\vspace{1mm}
	\mas_{[x,y]^\g}&=&\big[\maa_x,\mas_y\big]-\big[\maa_y,\mas_x\big].
	\end{array}
	\right.
\end{equation}
We claim that $\big[\mas_i,\mas_j\big]=0$ for any $i,j\in\{1,\ldots,\dim(V)\}$. Let $E:=\syma$ be the vector space of self-adjoint linear endomorphisms of $(\ai,\met^\ai)$ endowed with its canonical inner product $\langle S_1,S_2\rangle_E:=\tr(S_1\ro S_2)$. Define $\Gamma:\g\to\gl(E)$ by:
\begin{equation*}
\Gamma_x(S):=\big[\maa_x,S\big],\qquad\forall\,x\in\g,\,\,\forall \,S\in E.
\end{equation*}
One can easily verify that $\Gamma(\g)\subset\so(E,\met_E)$. Consider $T_0:V\to E,\,u\mapsto\mas_{\widetilde{u}}$. Keeping in mind the notations of Lemma \ref{L2}, for $z\in\h$, we have:
\begin{eqnarray*}
\left(\D_z^\Gamma T_0\right)(u)\,=\,\Gamma_z\left(\mas_{\widetilde{u}}\right)-\mas_{\widetilde{\A_z(u)}}\,=\,\big[\maa_z,\mas_{\widetilde{u}}\big]-\mas_{[z,\widetilde{u}]^\g}\,\overset{\eqref{repre}}{=}\,\big[\maa_{\widetilde{u}},\mas_z\big]\,=\,0.
%&=&\Gamma_z\left(T_0(u)\right)-T\left(\A_z(u)\right)\\
%&=&\Gamma_z\left(\mas_{\widetilde{u}}\right)-\mas_{[z,\widetilde{u}]^\g}\\
%&\overset{\eqref{repre}}{=}&\big[\maa_{\widetilde{u}},\mas_z\big]\quad=\quad 0.
\end{eqnarray*}
Hence, $\D_z^\Gamma T_0=0$ for any $z\in\h$. Further, we compute:
\begin{eqnarray*}
\DT_0^\Gamma(u,v)-\DT_0^\Gamma(v,u)&=&\big[\maa_{\widetilde{u}},\mas_{\widetilde{v}}\big]-\big[\maa_{\widetilde{v}},\mas_{\widetilde{u}}\big]-\mas_{\widetilde{\phi(u,v)}}\\
&\overset{\eqref{repre}}{=}&\mas_{[\widetilde{u},\widetilde{v}]^\g}-\mas_{[\widetilde{u},\widetilde{v}]^\g_\m}\\
&=&\mas_{[\widetilde{u},\widetilde{v}]^\g_\h}\\
&=&0.
\end{eqnarray*}
Therefore, $\DT^\Gamma_0$ is symmetric. In addition,
\begin{eqnarray*}
\somi\DT^\Gamma_0(u^o_i,u^o_i)&=&\somi\big[\maa_{i},\mas_{i}\big]-\somi T_0\big(\LS_{\uoi}(\uoi)\big)\\
&\overset{\eqref{zerosum}}{=}&\frac{1}{2}\somi\big[\ma_{i},\ma^*_{i}\big]\\
&=&0.
\end{eqnarray*}
As a result, combining these three last facts, the equality \eqref{epsi1} holds. On the other hand, for any $S\in E$, we have:
\begin{eqnarray*}
\rho^\Gamma(\uoi,\uoj)S&=&\Big[\maa_i,\big[\maa_j,S\big]\Big]-\Big[\maa_j,\big[\maa_i,S\big]\Big]-\Big[\maa_{\big[\widetilde{\uoi},\widetilde{\uoj}\big]^\g},S\Big]\\
&=&\Big[\big[\maa_i,\maa_j\big]-\maa_{\big[\widetilde{\uoi},\widetilde{\uoj}\big]^\g},S\Big]\\
&\overset{\eqref{repre}}{=}&-\,\Big[\big[\mas_i,\mas_j\big],S\Big].
\end{eqnarray*}
Put $\hat{\co}_{ij}:=\big[\mas_i,\mas_j\big]$, we have $\hat{\co}_{ij}^*=-\hat{\co}_{ij}$. We compute:
\begin{eqnarray*}
\big\langle \rho^\Gamma(\uoi,\uoj)T_0(\uoi),T_0(\uoj)\big\rangle_E&=&\big\langle\rho^\Gamma(\uoi,\uoj)\mas_i,\mas_j\big\rangle_E\\
&=&-\,\big\langle\big[\hat{\co}_{ij},\mas_i\big],\mas_j\big\rangle_E\\
&=&-\,\tr\left(\hat{\co}_{ij}\ro\mas_i\ro\mas_j-\mas_i\ro\hat{\co}_{ij}\ro\mas_j\right)\\
&=&-\,\tr\big(\hat{\co}_{ij}\ro\left(\mas_i\ro\mas_j-\mas_j\ro\mas_i\right)\big)\\
&=&-\,\tr\big(\hat{\co}_{ij}\ro\hat{\co}_{ij}\big)\\
&\overset{\eqref{innerHom}}{=}&\llangle\hat{\co}_{ij},\hat{\co}_{ij}\rrangle_{\gl(\ai),\met^\ai}.
\end{eqnarray*}
Since $\rico=0$, the equality \eqref{epsi1} gives:
\begin{equation*}
\sum_{i,j=1}^{\dim(V)}\Big|\Big|\DT^\Gamma_0(u^o_i,u^o_j) \Big|\Big|_E^2\,+\sum_{i,j=1}^{\dim(V)}\llangle\hat{\co}_{ij},\hat{\co}_{ij}\rrangle_{\gl(\ai),\met^\ai}\,=\,0.
\end{equation*}
This shows that $\hat{\co}_{ij}=\big[\mas_i,\mas_j\big]=0$, and therefore the $\mas_i$'s are simultaneously diagonal in a $\met^\ai$-orthonormal basis of $\ai$. Moreover, $\big(\D^\Gamma_{\widetilde{\uoi}}T_0\big)(\uoj)=\DT^\Gamma_0(u^o_i,u^o_j)=0$, which gives that $\D^\Gamma_{\widetilde{u}}T_0=0$ for any $u\in V$, and hence, $\D^\Gamma_{x}T_0=0$ for any $x\in\m$. However, since $\D^\Gamma_{z}T_0=0$ for any $z\in\h$ and $\g=\h\oplus\m$, one can conclude that $\D^\Gamma_xT_0=0$
 for any $x\in\g$, or equivalently,
\begin{equation}\label{ax}
\big[\maa_x,T_0(u)\big]=T_0\big(\A_x(u)\big),\qquad\forall\,x\in\g,\,\forall\,u\in V.
\end{equation}
Fix a $\met^\ai$-orthonormal basis of $\ai$ on which all the commuting self-adjoint linear endomorphisms $\mas_i$'s are diagonal. For each $x\in\g$, combining that $x-\widetilde{\mathrm{v}}_x\in\h$ with $\mas_z=0$ for any $z\in\h$, we get:
\begin{equation}\label{fin}
\mas_x\,=\,\mas_{x_\m}\,=\,T_0(\vx)\,\,=\somi \langle\vx,\uoi\rangle_V\mas_i,
\end{equation}
which is also diagonal in the same fixed basis. Using the fact that $T_0(u)$ is diagonal for any $u\in V$, the equality \eqref{ax} gives $\big[\maa_x,T_0(u)\big]=0$. In addition, since we clearly have $\big[\mas_x,T_0(u)\big]=0$, we deduce that:
\begin{equation}\label{ax2}
\big[\ma_x,T_0(u)\big]=0,\qquad\forall\,x\in\g,\,\forall\,u\in V.
\end{equation}
Let us show that $T_0=0$. For each $u\in V$, take a real eigenvalue $\mu(u)$ of $T_0(u)$. It follows from \eqref{ax2} that the $\mu(u)$-eigenspace $\ker\big(T_0(u)-\mu(u)\id_\ai\big)$ is a nonzero ideal of $(\g,\crog)$ which is contained in $\ai$. So, by minimality of $\ai$, we obtain that $T_0(u)=\mu(u)\id_\ai$. Thus,
\begin{equation*}
\mu(u)\dim(\ai)=\tr\big(T_0(u)\big)=\tr\big(\mas_{\widetilde{u}}\big)=\tr\big(\ma_{\widetilde{u}}\big)\overset{\eqref{trac=0}}{=}0.
\end{equation*}
As a result, since $\ai$ is nonzero, we have $\mu(u)=0$, and hence $T_0(u)=0$ for any $u\in V$. According to \eqref{fin}, we obtain that $\mas_x=0$, or equivalently, $\ma_x=\maa_x\in\so(\ai,\met^\ai)$ for any $x\in\g$. This completes the proof.
\end{proof}

\section{The proof of Theorem \ref{mainresult}}\label{S4}

Let us start with the following lemma:

\begin{lemma}
Let $(V,\metv,\mathcal{R})$ be a curved Euclidean space, and let $\g$ be a vector subspace of $\ev$ satisfying the hypotheses of Theorem \textnormal{\ref{mainresult}}. Let $\ai$ be an ideal of $(\g,\crog)$ which admits an inner product $\met^\ai$ such that $\adg_{x|\ai}\in\so(\ai,\met^\ai)$ for any $x\in\g$. Then,
\begin{equation}\label{RicLem=0}
\somk\ric\left(\mathrm{v}_{a^o_k},\mathrm{v}_{a^o_k}\right)\,=\somk\llangle\A_{a^o_k},\A_{a^o_k}\rrangle_{\gl(V)},
\end{equation}
for any $\met^\ai$-orthonormal basis $(a^o_1,\ldots,a^o_{\dim(\ai)})$ of $\ai$.
\end{lemma}

\begin{proof}
Keeping in mind the notations of Lemma \ref{L2}, we define $\Gamma:\g\to\so(\ai,\met^\ai),\,\,x\mapsto\adg_{x|\ai}$ and $T_0\in\Hom(V,\ai)$ as follows:
\begin{equation*}
\langle T_0(u),a\rangle^\ai=\langle u,\pr_1(a)\rangle_V=\langle u,\mathrm{v}_a\rangle_V,
\end{equation*}
for all $u\in V$ and $a=(\mathrm{v}_a,\A_a)\in\ai$. For $x=(\mathrm{v}_a,\A_x)\in\g$, we compute:
\begin{eqnarray}\label{lem0x}
\big\langle\left(\D^\Gamma_xT_0\right)(u),a\big\rangle^\ai&=&\big\langle\Gamma_x\big(T_0(u)\big),a\big\rangle^\ai-\big\langle T_0\big(\A_x(u)\big),a\big\rangle^\ai\nonumber\\
&=&-\,\big\langle T_0(u),[x,a]^\g\big\rangle^\ai-\big\langle T_0\big(\A_x(u)\big),a\big\rangle^\ai\nonumber\\
&=&-\,\big\langle u,\pr_1\big([x,a]^\g\big)\big\rangle_V-\big\langle\A_x(u),\mathrm{v}_a\big\rangle_V\nonumber\\
&\overset{\eqref{Liebrack}}{=}&-\,\big\langle u,\A_x(\mathrm{v}_a)-\A_a(\mathrm{v}_x)\big\rangle_V-\big\langle\A_x(u),\mathrm{v}_a\big\rangle_V\nonumber\\
&=&\langle u,\A_a(\mathrm{v}_x)\rangle_V.
\end{eqnarray}
In particular, $\D^\Gamma_zT_0=0$ for all $z\in\h$, and $\DT^\Gamma_0(u,v)=-\DT^\Gamma_0(v,u)$ for any $u,v\in V$. Thus, from \eqref{epsi-1}, since $\rho^\Gamma=0$, we obtain that:
\begin{equation}\label{lem00}
\sum_{i,j=1}^{\dim(V)}\Big|\Big|\DT^\Gamma_0(u^o_i,u^o_j) \Big|\Big|_\ai^2=\sum_{i=1}^{\dim(V)}\big\langle T_0\big(\rico(u_i^o)\big),T_0(u^o_i)\big\rangle^\ai,
\end{equation}
where $(u^o_1,\ldots,u^o_{\dim(V)})$ is an orthonormal basis of $(V,\metv)$. The left-hand side of \eqref{lem00} gives:
\begin{eqnarray*}
\sum_{i,j=1}^{\dim(V)}\Big|\Big|\DT^\Gamma_0(u^o_i,u^o_j) \Big|\Big|_\ai^2&=&\sum_{i,j=1}^{\dim(V)}\big\langle\DT^\Gamma_0(u^o_i,u^o_j),\DT^\Gamma_0(u^o_i,u^o_j)\big\rangle^\ai\\
&=&\somij\somk\left(\big\langle\DT^\Gamma_0(u^o_i,u^o_j),a^o_k\big\rangle^\ai\right)^2\\
&=&\somij\somk\left(\big\langle\big(\D^\Gamma_{\widetilde{\uoi}}T_0\big)(u^o_j),a^o_k\big\rangle^\ai\right)^2\\
&\overset{\eqref{lem0x}}{=}&\somij\somk \left(\langle\A_{a^o_k}(\uoi),\uoj\rangle_V\right)^2\\
&=&\somk\somi\langle\A_{a^o_k}(\uoi),\A_{a^o_k}(\uoi)\rangle_V\\
&=&\somk\llangle\A_{a^o_k},\A_{a^o_k}\rrangle_{\gl(V)}.
\end{eqnarray*}
Similarly, the right-hand side of \eqref{lem00} yields:
\begin{eqnarray*}
\somi\big\langle T_0\big(\rico(u_i^o)\big),T_0(u^o_i)\big\rangle^\ai&=&\somi\somk\big\langle T_0\big(\rico(u_i^o)\big),a^o_k\big\rangle^\ai\langle T_0(\uoi),a^o_k\rangle^\ai\\
&=&\somi\somk\langle\rico(\uoi),\mathrm{v}_{a^o_k}\rangle_V\langle\uoi,\mathrm{v}_{a^o_k}\rangle_V\\
&=&\somk\somi\langle\rico\big(\mathrm{v}_{a^o_k}\big),\uoi\rangle_V\langle\mathrm{v}_{a^o_k},\uoi\rangle_V\\
&=&\somk \langle\rico\big(\mathrm{v}_{a^o_k}\big),\mathrm{v}_{a^o_k}\rangle_V\\
&=&\somk\ric\left(\mathrm{v}_{a^o_k},\mathrm{v}_{a^o_k}\right),
\end{eqnarray*}
which finishes the proof.
\end{proof}

Now, let us prove our main result of this paper:

\begin{proof}[Proof of Theorem \textnormal{\ref{mainresult}}]
We proceed by induction on $\dim(V)$. If $V=\{0\}$, there is nothing to prove. Otherwise, $\g\neq\{0\}$, since $\g$ projects onto $V$. So, take a nonzero minimal ideal $\ai$ of $(\g,\crog)$ and endowed it with the inner product $\met^\ai$ of Theorem \ref{theoS2}. Put $U:=\pr_1(\ai)$, $W:=U^{\perp_{\metv}}$, and equip the vector space $W$ with the inner product $\met_W:=\met_{V|W\times W}$. We claim that the restriction of $\mathcal{R}$ to $W$, denoted by $\mathcal{R}_W$, is an algebraic curvature tensor on $(W,\met_W)$. Indeed, using \eqref{RicLem=0} and the fact that $\rico=0$, one can deduce that $\A_a=0$ for any $a\in\ai$. Thus, $\ai=\big\{(u,0)\in\g\,\,|\,\,\,u\in U\big\}$ and $U\neq \{0\}$. Moreover, for any $x=(\vx,\A_x)\in\g$ and $a=(\mathrm{u}_a,0)\in\ai$, since $\ai$ is an ideal, we have:
\begin{equation*}
\big(\A_x(\mathrm{u}_a),-\mathcal{R}(\vx,\mathrm{u}_a)\big)\overset{\eqref{Liebrack}}{=}[x,a]^\g\in U\times\{0\}.
\end{equation*}
Hence, $\A_x(U)\subseteq U$ and $\mathcal{R}(U,V)=\mathcal{R}(V,U)=0$. Since $\A_x\in\so(V,\metv)$, we also have $\A_x(W)\subseteq W$ for any $x\in\g$. Furthermore, the symmetry of the algebraic curvature tensor $\langle\mathcal{R}(v_1,v_2)u,v_3\rangle_V=\langle\mathcal{R}(u,v_3)v_1,v_2\rangle_V$ (see e.g. \cite[p. 202]{Lee}) gives $\mathcal{R}(V,V)U=0$. It follows that $\mathcal{R}(v_1,v_2)(W)\subseteq W$ for any $v_1,v_2\in V$, and therefore $(W,\met_W,\mathcal{R}_W)$ is a curved Euclidean space with dimension less than $\dim(V)$, where $\mathcal{R}_W:W\times W\to\so(W,\met_W)$ is given by $(w_1,w_2)\mapsto \mathcal{R}(w_1,w_2)_{|W}$. In addition, $(W,\met_W,\mathcal{R}_W)$ is Ricci-flat, i.e., $\rico_W=0$. To convince the reader, let $(u_1^o,\ldots,u^o_{\dim(U)})$ be an orthonormal basis of $(U,\met_{V|U\times U})$ and let $(w_1^o,\ldots,w^o_{\dim(W)})$ be an orthonormal basis of $(W,\met_W)$. For any $w_1,w_2\in W$, using the facts that $\mathcal{R}(U,V)=0$ and $V=U\overset{\perp}{\oplus} W$, we have:
\begin{eqnarray*}
0&=&\langle\rico(w_1),w_2\rangle_V\\
&=&\sum_{i=1}^{\dim(U)}\big\langle\mathcal{R}\big(\uoi,w_1\big)w_2,\uoi\big\rangle_V+\sum_{j=1}^{\dim(W)}\big\langle\mathcal{R}\big(w_j^o,w_1\big)w_2,w_j^o\big\rangle_V\\
&=&\sum_{j=1}^{\dim(W)}\big\langle\mathcal{R}_W\big(w_j^o,w_1\big)w_2,w_j^o\big\rangle_W\\
&=&\langle\rico_W(w_1),w_2\rangle_W.
\end{eqnarray*}
Now, put $\mathfrak{e}(W):=W\times\so(W,\met_W)$, then define a linear map $\pi:\g\to\mathfrak{e}(W)\subset\mathfrak{e}(V)$ as follows:
\begin{equation}\label{pii}
\pi(x):=\big(\mathrm{w}_x,\A^W_x\big),
\end{equation}
for any $x=(\vx,\A_x)\in\g$, where $\mathrm{w}_x:=(\vx)_W$ and $\A^W_x:=\A_{x|W}$. We claim that the vector subspace $\g_W:=\pi(\g)\subset\mathfrak{e}(W)$ satisfies the hypotheses of Theorem \ref{mainresult}. In fact, the surjectivity of $\pr_{1|\g_W}:\g_W\to W$ follows from the following commutatif diagram:
\begin{equation*}
	\xymatrix{
		\g\ar[d]_{\pi}\ar[rr]^{\pr_{1|\g}} && V\ar[d]^{\operatorname{pr}^\perp_{W}}\\
		\g_W\ar[rr]^{\pr_{1|\g_W}}&& W.	}
\end{equation*}
Further, in order to establish that the operation
\begin{equation}\label{LieAlgprm}
\Big[(w_1,B_1),\big(w_2,B_2\big)\Big]^{\g_W}:=\big(B_1(w_2)-B_2(w_1),[B_1,B_2]-\mathcal{R}_W(w_1,w_2)\big),
\end{equation}
with $(w_1,B_1),(w_2,B_2)\in\mathfrak{e}(W)$, is a Lie bracket on $\g_W$, it suffices to show that $\pi\big([x,y]^\g\big)=\big[\pi(x),\pi(y)\big]^{\g_W}$ for any $x,y\in\g$. We compute:
\begin{eqnarray*}
\pi\big([x,y]^\g\big)&=&\pi\Big(\big[(\vx,\A_x),(\vy,\A_y)\big]^\g\Big)\\
&=&\pi\Big(\big(\A_x(\vy)-\A_y(\vx),[\A_x,\A_y]-\mathcal{R}(\vx,\vy)\big)\Big)\\
&\overset{\eqref{pii}}{=}&\Big(\big(\A_x(\vy)-\A_y(\vx)\big)_W,[\A_x,\A_y]_{|W}-\mathcal{R}(\vx,\vy)_{|W}\Big)\\
&=&\Big(\A_x\big((\vy)_W\big)-\A_y\big((\vx)_W\big),\big[\A_{x|W},\A_{y|W}\big]-\mathcal{R}\big((\vx)_W,(\vy)_W\big)_{|W}\Big)\\
&=&\Big(\A_x(\mathrm{w}_y)-\A_y(\mathrm{w}_x),\big[\A^W_x,\A_y^W\big]-\mathcal{R}_W(\mathrm{w}_x,\mathrm{w}_y)\Big)\\
&=&\Big[(\mathrm{w}_x,\A_x^W),\big(\mathrm{w}_y,\A_y^W\big)\Big]^{\g_W}\\
&=&\big[\pi(x),\pi(y)\big]^{\g_W},
\end{eqnarray*}
where in the forth equality we used the facts that $\A_x(U)\subseteq U$, $\A_x(W)\subseteq W$, and $\mathcal{R}(U,V)=\mathcal{R}(V,U)=0$. As a consequence, $(W,\met_W,\mathcal{R}_W)$ is a Ricci-flat curved Euclidean space with $\dim(W)<\dim(V)$, for which there exists a vector subspace $\g_W\subset\mathfrak{e}(W)$ that projects onto $W$ and is a Lie algebra under \eqref{LieAlgprm}. The induction hypothesis implies that $\mathcal{R}_W=0$, and therefore $\mathcal{R}=0$, since all components
involving $U$ already vanish. 
\end{proof}

Recall that, a Riemannian manifold $(M,\mathrm{g})$ is called \textit{flat} (resp. \textit{Ricci-flat}) if the Riemann curvature tensor of the Levi-Civita connection $\nabla^{\mathrm{g}}$ vanishes (resp. the Ricci curvature tensor of $\nabla^{\mathrm{g}}$ vanishes). In addition, a Riemannian manifold $(M,\mathrm{g})$ is called \textit{homogeneous} if there exists a Lie group $G$ such that: $G$ acts smoothly, transitively, and by isometries on $(M,\mathrm{g})$.
We end this paper by the following result, which establishes Corollary \ref{Alkseee}.

\begin{corollary}
Let $(M,\mathrm{g})$ be a Ricci-flat homogeneous Riemannian manifold. Then, $(M,\mathrm{g})$ is flat.
\end{corollary}

\begin{proof}
Troughout the proof, we identify $M$ with the quotient space $G/H$, where $G$ is a fixed Lie group acting smoothly, transitively, and by isometries on $(M,\mathrm{g})$, and $H$ is a closed subgroup of it (the isotropy subgroup at a fixed point $p\in M$). Denote by $(\g,\crog)$ (resp. $\h$) the Lie algebra of $G$ (resp. $H$), and let $\g=\h\oplus\m$ be a fixed reductive decomposition (such a decomposition always exists; e.g. \cite[p. 210]{KowSz}), meaning that $\m$ is a vector subspace of $\g$ suh that $\Ad^G_h(\m)=\m$ for any $h\in H$. In particular, $[\h,\m]^\g\subseteq\m$. Following \cite[p. 200]{Kob2}, the Riemannian metric "$\mathrm{g}$" gives rise to an inner product $\met_\m$ on $\m$ which is $\Ad^G_H$-invariant. In particular, $\adg_{z|\m}\in\so(\m,\met_\m)$ for any $z\in\h$. Moreover, since the Levi-Civita connection $\n^\mathrm{g}$ is $G$-invariant, then according to \cite[p. 43]{Nom1}, it is completely determined by the $\Ad^G_H$-invariant product $\LS^\mathrm{g}:\m\times\m\to\m$ given by (see \cite[p. 201]{Kob2}):
\begin{equation*}
	\langle\LS^\mathrm{g}_u(v),w\rangle_\m=\tfrac{1}{2}\Big\{\langle[u,v]^\g_\m,w\rangle_\m+\langle[w,u]^\g_\m,v\rangle_\m+\langle u,[w,v]^\g_\m\rangle_\m\Big\},
\end{equation*}
for any $u,v,w\in\m$. In particular, $\big[\adg_{z|\m},\Ll_u\big]=\Ll_{[z,u]^\g}$ for all $u\in\m$ and $z\in\h$. Further, it is clear that the torsion $\mathcal{T}^{\mathrm{g}}$, the Riemann curvature $\mathcal{R}^\mathrm{g}$, and the Ricci curvature $\rico^\mathrm{g}$ tensor fields of $\n^\mathrm{g}$ are also $G$-invariant. Therefore, from \cite[pp. 45-47]{Nom1}, $\mathcal{T}^\mathrm{g}$, $\mathcal{R}^\mathrm{g}$, and $\rico^\mathrm{g}$ are entirely determined by the following tensors on $\m$:
\begin{eqnarray}
	\mathcal{T}^\mathrm{g}_\m(u,v)&=&\Ll_u(v)-\Ll_v(u)-[u,v]^\g_\m\label{Tor};\nonumber\\
	\mathcal{R}^\mathrm{g}_\m(u,v)&=&\big[\Ll_u,\Ll_v\big]-\Ll_{[u,v]^\g_\mathfrak{m}}-\adg_{[u,v]^\g_\h};\label{Curv}\\
	\langle\rico^\mathrm{g}_\m(u),v\rangle_\m&=&\tr\big(w\mapsto\mathcal{R}^\mathrm{g}_\m(w,u)v\big)\nonumber,
\end{eqnarray}
for any $u,v,w\in\m$. In particular, $(\m,\met_\m,\mathcal{R}^\mathrm{g}_\m)$ is a curved Euclidean space and it is flat (resp. Ricci-flat) if and only if $(M,\mathrm{g})$ is flat (resp. Ricci-flat). On the other hand, the fact that $\n^\mathrm{g}$ is compatible with the Riemannian metric "$\mathrm{g}$" (i.e., $\n^\mathrm{g}\mathrm{g}=0$) is equivalent to $\Ll_u\in\so(\m,\met_\m)$ for any $u\in\m$, and the fact that $\n^\mathrm{g}$ is torsion-free (i.e., $\mathcal{T}^\mathrm{g}=0$) is equivalent to:
\begin{equation}\label{TorsionFreeMetric}
\Ll_u(v)-\Ll_v(u)=[u,v]^\g_\m,\quad\qquad\forall\,u,v\in\m.
\end{equation}
It is now clear that the desired result follows from Theorem \ref{mainresult} if one can find a vector subspace $\mathcal{I}(\m)$ of $\mathfrak{e}(\m):=\m\times\so(\m,\met_\m)$ which projects onto $\m$ and is a Lie algebra under the operation
\begin{equation*}
\big[(u,X),(v,Y)\big]^{\mathcal{I}(\m)}:=\big(X(v)-Y(u),[X,Y]-\mathcal{R}^\mathrm{g}_\m(u,v)\big),
\end{equation*}
for $(u,X),(v,Y)\in\mathfrak{e}(\m)$. Consider the following linear map:
\begin{equation*}
\Psi:\g\longrightarrow\mathfrak{e}(\m),\qquad x\longmapsto \big(x_\m,\Ll_{x_\m}+\ad^\g_{x_\h|\m}\big),
\end{equation*}
and set $\mathcal{I}(\m):=\operatorname{Im}(\Psi)$. We claim that $\mathcal{I}(\m)$ satisfies the requirements above. In fact, it is easy to see that $\pr_{1|\mathcal{I}(\m)}:\mathcal{I}(\m)\to\m$ is surjective. To prove that $\cro^{\mathcal{I}(\m)}$ is a Lie bracket on $\mathcal{I}(\m)$, we will show that $\big[\Psi(x),\Psi(y)\big]^{\mathcal{I}(\m)}=\Psi\big([x,y]^\g\big)$ for any $x,y\in\g$. We compute:
\begin{eqnarray*}
\big[\Psi(x),\Psi(y)\big]^{\mathcal{I}(\m)}&=&\Big[\big(x_\m,\Ll_{x_\m}+\adg_{x_\h|\m}\big),\big(y_\m,\Ll_{y_\m}+\adg_{y_\h|\m}\big)\Big]^{\mathcal{I}(\m)}\\
&\overset{\eqref{TorsionFreeMetric}}{=}&\Bigg([x_\m,y_\m]_\m^\g+[x_\h,y_\m]^\g-[y_\h,x_\m]^\g,\Big[\Ll_{x_\m}+\adg_{x_\h|\m},\Ll_{y_\m}+\adg_{y_\h|\m}\Big]-\mathcal{R}^\mathrm{g}_\m(x_\m,y_\m)\Bigg)\\
&=&\Bigg([x,y]^\g_\m\,,\,\big[\Ll_{x_\m},\Ll_{x_\m}\big]+\underbrace{\big[\Ll_{x_\m},\adg_{y_\h|\m}\big]}_{=\,\Ll_{[x_\m,y_\h]^\g}}+\underbrace{\big[\adg_{x_\h|\m},\Ll_{y_\m}\big]}_{=\,\Ll_{[x_\h,y_\m]^\g}}+\adg_{[x_\h,y_\h]^\g|\m}-\mathcal{R}^\mathrm{g}_\m(x_\m,y_\m)\Bigg)\\
&\overset{\eqref{Curv}}{=}&\Bigg([x,y]^\g_\m\,,\,\Ll_{[x_\m,y_\h]^\g}+\Ll_{[x_\h,y_\m]^\g}+\adg_{[x_\h,y_\h]^\g|\m}+\Ll_{[x_\m,y_\m]_\m^\g}+\adg_{[x_\m,y_\m]_\h^\g|\m}\Bigg)\\
&=&\Big([x,y]^\g_\m\,,\,\Ll_{[x,y]^\g_\m}+\adg_{[x,y]^\g_\h|\m}\Big)\\
&=&\Psi\big([x,y]^\g\big).
\end{eqnarray*}
Thus, Theorem \ref{mainresult} allows us to draw the desired conclusion, thereby completing the proof.
\end{proof}

\textbf{Conflicts of interest}. The authors declare that they have no competing interests.

\textbf{Funding.} The authors received no financial support for this work.

\textbf{Data availability.} Not applicable to this work.

%\section*{Acknowledgments}
%The authors would like to thank the anonymous reviewers for their valuable suggestions.

\bibliographystyle{amsplain}

\end{document}